\documentclass[12pt]{article}
\usepackage{graphicx}
\usepackage{amsmath,amsthm,amssymb,enumerate}
\usepackage{euscript,mathrsfs}
\usepackage{color}
\IfFileExists{dsfont.sty}{\usepackage{dsfont}}{\let\mathds\mathbf}
\usepackage{url}
\usepackage[left=2cm,right=2cm,top=3.5cm,bottom=3.5cm]{geometry}
\usepackage{color}
\usepackage[framemethod=tikz]{mdframed}
\allowdisplaybreaks
\usepackage{esint}

\IfFileExists{soul.sty}{\usepackage{soul}}{}

\catcode`\@=11 \@addtoreset{equation}{section}

\catcode`\@=12

\newtheorem{Theorem}{Theorem}[section]
\newtheorem{Proposition}[Theorem]{Proposition}

\newtheorem{Lemma}[Theorem]{Lemma}
\newtheorem{Corollary}[Theorem]{Corollary}

\theoremstyle{definition}
\newtheorem{Definition}[Theorem]{Definition}

\newtheorem{Remark}[Theorem]{Remark}

\newcommand{\bTheorem}[1]{
	\begin{Theorem} \label{T#1} }
	\newcommand{\eT}{\end{Theorem}}

\newcommand{\bProposition}[1]{
	\begin{Proposition} \label{P#1}}
	\newcommand{\eP}{\end{Proposition}}

\newcommand{\bLemma}[1]{
	\begin{Lemma} \label{L#1} }
	\newcommand{\eL}{\end{Lemma}}

\newcommand{\bCorollary}[1]{
	\begin{Corollary} \label{C#1} }
	\newcommand{\eC}{\end{Corollary}}

\newcommand{\bRemark}[1]{
	\begin{Remark} \label{R#1} }
	\newcommand{\eR}{\end{Remark}}

\newcommand{\bDefinition}[1]{
	\begin{Definition} \label{D#1} }
	\newcommand{\eD}{\end{Definition}}

\newcommand{\bDU}{\mathbb{D} \vU}
\newcommand{\bDu}{\mathbb{D} \vu}

\newcommand{\avg}[1]{\left\{\!\left\{#1\right\}\!\right\}}

\newcommand{\jump}[1]{\left[ \!\left[ #1 \right] \!\right]}

\newcommand{\bfphi}{\boldsymbol{\varphi}}
\newcommand{\bfvarphi}{\boldsymbol{\varphi}}

\newcommand{\bFormula}[1]{
	\begin{equation} \label{#1}}
	\newcommand{\eF}{\end{equation}}

\newcommand{\faces}{\mathcal{E}}
\newcommand{\facesint}{\mathcal{E}_{\rm int}}

\newcommand{\Cd}{C({\rm data})}

\newcommand{\Ov}[1]{\overline{#1}}

\newcommand{\vr}{\varrho}

\newcommand{\vu}{\vc{u}}
\newcommand{\vm}{\vc{m}}

\newcommand{\vn}{\vc{n}}

\newcommand{\vc}[1]{{\bf #1}}

\newcommand{\Div}{{\rm div}_x}
\newcommand{\Grad}{\nabla_x}

\newcommand{\dx}{\,{\rm d} {x}}

\newcommand{\dt}{\,{\rm d} t }

\newcommand{\vU}{\vc{U}}

\newcommand{\intO}[1]{\int_{\Omega} #1 \ \dx}

\newcommand{\vv}{\vc{v}}
\newcommand{\vw}{\vc{w}}

\newcommand{\D}{{\rm d}}

\newcommand{\ep}{\varepsilon}

\newcommand{\br}{ \nonumber \\ }

\def\softd{{\leavevmode\setbox1=\hbox{d}%
		\hbox to 1.05\wd1{d\kern-0.4ex{\char039}\hss}}}
\definecolor{Cgrey}{rgb}{0.85,0.85,0.85}
\definecolor{Cblue}{rgb}{0.50,0.85,0.85}
\definecolor{Cred}{rgb}{1,0,0}
\definecolor{fancy}{rgb}{0.10,0.85,0.10}
\definecolor{amaranth}{rgb}{0.9, 0.17, 0.31}

\newcommand\Cbox[2]{%
	\newbox\contentbox%
	\newbox\bkgdbox%
	\setbox\contentbox\hbox to \hsize{%
		\vtop{
			\kern\columnsep
			\hbox to \hsize{%
				\kern\columnsep%
				\advance\hsize by -2\columnsep%
				\setlength{\textwidth}{\hsize}%
				\vbox{
					\parskip=\baselineskip
					\parindent=0bp
					#2
				}%
				\kern\columnsep%
			}%
			\kern\columnsep%
		}%
	}%
	\setbox\bkgdbox\vbox{
		\color{#1}
		\hrule width  \wd\contentbox %
		height \ht\contentbox %
		depth  \dp\contentbox
		\color{black}
	}%
	\wd\bkgdbox=0bp%
	\vbox{\hbox to \hsize{\box\bkgdbox\box\contentbox}}%
	\vskip\baselineskip%
}

\mdfdefinestyle{MyFrame}{%
	linecolor=black,
	outerlinewidth=1pt,
	roundcorner=5pt,
	innertopmargin=\baselineskip,
	innerbottommargin=\baselineskip,
	innerrightmargin=10pt,
	innerleftmargin=10pt,
	backgroundcolor=white!20!white}

\newcommand{\red}{\textcolor{red}}

\newcommand{\aleq}{\lesssim}

\newcommand{\divh}{{\rm div}_h}

\newcommand{\Id}{{\rm Id}\,}

\allowdisplaybreaks

\begin{document}


\title{\bf Discrete data assimilation to a model of a compressible viscous fluid}

\author{Eduard Feireisl$^{1}$
	\thanks{
		The work of E.F.\ was partially supported by the
		Czech Science Foundation (GA\v CR), Grant Agreement
		24--11034S. The Institute of Mathematics of the Academy of Sciences of
		the Czech Republic is supported by RVO:67985840.
		E.F.\ is a member of the Ne\v cas Center for Mathematical Modelling.} 
	\and  M\u ad\u alina Petcu$^{2,3}$ \and Bangwei She$^4$}

\date{}

\maketitle

\medskip

\centerline{${}^1$Institute of Mathematics of the Academy of Sciences of the Czech Republic}
\centerline{\v Zitn\' a 25, CZ-115 67 Praha 1, Czech Republic}

\bigskip

\centerline{${}^2$Laboratoire de Math\' ematiques et Applications, UMR CNRS 7348 - SP2MI}

\centerline{Universit\' e de Poitiers, Boulevard Marie et Pierre Curie - T\' el\' eport 2}

\centerline{86962 Chasseneuil, Futuroscope Cedex,
	France}

\centerline{${}^3$The Institute of Mathematics of the Romanian Academy, Bucharest, Romania}

\bigskip 

\centerline{${}^4$Academy for Multidisciplinary Studies, Capital Normal University}
\centerline{West 3rd Ring North Road 105, 100048 Beijing, P. R. China}

\begin{abstract}
	
We consider a discrete data assimilation problem for a model of a compressible viscous fluid. The data are represented 
by a family of interpolation operators applied to the exact (observed) solution at a given finite sequence of times 
$t_1 < \dots < t_N$. They are incorporated in the approximate (synchronized) system as a perturbation 
of the state variables at the times $t_i$, $i=1,\dots, N$. The convergence of the synchronized solution to the observed solution is shown on the prediction interval as the observation mesh is refined.
For a fully discrete finite volume realization, we prove its energy stability and relative energy estimates.

\end{abstract}

\section{Introduction}
\label{o}

We consider the time evolution of a simple model of a compressible viscous fluid, where the temperature changes are ignored. The fluid mass density $r = r(t,x)$ and the velocity $\vU = \vU(t,x)$ are governed by the \emph{Navier--Stokes system} of field equations: 
\begin{align} 
	\partial_t r + \Div (r \vU) &= 0, \label{o1} \\
	\partial_t ( r \vU) + \Div (r \vU \otimes \vU) +  \Grad p(r) &= \Div \mathbb{S}(\bDU) + r \vc{g}, \label{o2} 
\end{align}
where $p$ is the pressure, and
the viscous stress is given by Newton's rheological law 
\begin{align}	
	\mathbb{S}(\bDU) &= \mu \left( \Grad \vU + \Grad^t \vU - \frac{2}{d} \Div \vU \mathbb{I} \right) + \lambda \Div \vU \mathbb{I} ,\ \mu > 0,\ \lambda \geq 0.
	\label{o3} 	
\end{align}	
Here $\mathbb D\vv=(\Grad\vv+\Grad^t\vv)/2$.
The fluid occupies the flat torus $\Omega \mathrel{=}\mathbb T^d=([0,1]_{\{0,1\}})^d$, $d=2,3$, represented by the unit box with opposite faces identified. All spatial functions and initial data are periodic. In particular,
\begin{equation} \label{o4}
  (r,\vU,\vc{g})(t,x+\vc{e}_i)=(r,\vU,\vc{g})(t,x),\qquad i=1,\ldots,d,
\end{equation}
where $\vc{e}_i$ is the $i$th coordinate vector.
The motion is driven by a prescribed \emph{volume force} $\vc{g} = \vc{g}(t,x)$ representing the effect of the ``outer world''. 

The \emph{observed solution} $(r, \vU)$ is considered in the time interval $(T^-, T^+)$, where 
\begin{equation} \label{o5}
	- \infty < T^- < 0 < T^+ < \infty.
\end{equation}
The initial state of the system at $t = T^-$ is {\it a priori} not known, which prevents direct numerical simulation. Instead, the 
only piece of information available consists of the values of \emph{interpolation operators} $I_\delta [r, \vU]$ at specific times $t_1, \dots, t_N$ in the 
\emph{observation period} $[0 = t_0, T = t_N]$. The objective of a \emph{discrete data assimilation (DDA) method} is to incorporate the 
data $I_\delta[r, \vU](t_n)$, $n=1,\dots, N$ in a \emph{synchronized system} in such a way that its solution $[\vr, \vu]$ is close 
to $[r, \vU]$ in the \emph{prediction period} $(T, T^+)$. In real-world applications, the observation period is typically much shorter 
than the prediction period (see, e.g., Lean et al. \cite{LBHBM}).

Foias et al. \cite{FoMoTi} developed a discrete data assimilation method inspired by the seminal paper by Azouani et al. \cite{AzOlTi}. In the method of Foias et al., the discrete data at the time $t_n$ are extended to be constant in $[t_n, t_{n+1})$, 
and then the continuous data assimilation method based on suitable nudging of the system is applied. In the alternative approach,  
proposed by Hayden et al. \cite{HaOlTi} (see also Hammoud et al. \cite{HaLeMTiHoKn}), the observed and synchronized systems 
of equations are the same in the time intervals $[t_n, t_{n+1})$, while the initial data at the time $t_n$ for the synchronized system are chosen as a suitable perturbation of $I_\delta[r, \vU](t_n)$. The authors consider an infinite observation period, meaning $T = \infty$, and show exponential convergence of the synchronized to the observed solution for $t \to \infty$

Following the strategy of \cite{HaOlTi}, we consider the synchronized system in the form  
\begin{align} 
	\partial_t \vr + \Div (\vr \vu) &= 0, \br
	\partial_t ( \vr \vu) + \Div (\vr \vu \otimes \vu) +  \Grad p(\vr) &= \Div \mathbb{S}(\bDu) + \vr \vc{g},  
	\label{oS1}	
\end{align}
with the same periodic boundary conditions 
\begin{equation} \label{oS2}
    (\vr,\vu)(t,x+\vc{e}_i)=(\vr,\vu)(t,x),\qquad i=1,\ldots,d,
\end{equation}	
defined in the time intervals 
\begin{equation} \label{oS3}
t \in [0 = t_0, t_1) \cup \left( \bigcup_{n=1}^{N-1} [t_n, t_{n+1}) \right) \cup [T, T^+),\ x \in \Omega.
\end{equation}
The initial data for the synchronized system are chosen as 
\[\begin{aligned}\relax
[\vr, \vr \vu](0, \cdot) &= [\vr_0, \vm_0] \ \mbox{of finite energy},\\
[\vr, \vr \vu](t_n, \cdot) &= \Big[ I_\delta [r](t_n), I_\delta[r](t_n) I_\delta[ \vU] (t_n) \Big] + \chi_n ,\ n = 1, \dots, N,
\end{aligned}\]
for suitable perturbations $\chi_n$ that may depend on the synchronized solution on $(t_{n-1},t_n)$.

Continuous data assimilation for the barotropic system, including a finite observation period followed by prediction, was studied in \cite{Feireisl2026DA}. More recently, Anandan et al.~\cite{ALZ} derived relative energy estimates for a semidiscrete discontinuous Galerkin approximation of this nudging method over both the observation and prediction periods. 
Here we use discrete observation resets and a time average of the unresolved velocity. 
Compared to the existing results available in the literature, the present problem features new essential difficulties:
\begin{itemize}
\item  Global-in-time strong solvability is not guaranteed for either system, even if the initial data are regular. 
 For examples of finite-time blow-up of classical solutions,
see Merle et al.~\cite{MeRaRoSzbis}. For related self-similar profiles, see 
Buckmaster et al. \cite{BUCLGS} and Merle et al. \cite{MeRaRoSz}. 
\item In contrast with \cite{HaOlTi}, both the length of the observation period $T$ and the number of observation times $t_n$ are finite.
\item The parameters used in the proposed data assimilation method depend on the length of the prediction interval $T^+ - T$.
\end{itemize}

\section{Observed system}
\label{O}

In this section, we summarize the basic properties of solutions to the observed system \eqref{o1}--\eqref{o4}. 
Our principal hypothesis asserts that the solution $[r, \vU]$ remains bounded in the whole time interval $[T^-, T^+)$, 
\begin{equation} \label{O1}
r(t, \cdot) \leq \Ov{r},\ |\vU(t, \cdot) | \leq  \Ov{U}  \ \mbox{for any}\ t \in [T^-, T^+).
\end{equation}
Moreover, we suppose the initial state belongs to the regularity class
\begin{align} 
r(T^-, \cdot) &\in W^{1,q}(\Omega),\ r(T^-, \cdot)|_{\Ov{\Omega}} > 0,\br \vU(T^-, \cdot) 
&\in W^{2 (1 - \frac{1}{q}), q}(\Omega; R^{d}),
\ \mbox{for some}\ q > d,
\label{o6}
\end{align}
and 
\begin{equation} \label{o7}
\vc{g} \in L^\infty((T^-, T^+) \times \Omega; R^{d}).
\end{equation}	
We set 
\begin{align} \label{O2}
\| r(T^-, \cdot) \|_{W^{1,q}(\Omega)} + 
\| r(T^-, \cdot)^{-1} \|_{L^\infty(\Omega)} + \| \vU(T^-, \cdot) \|_{W^{2 (1 - \frac{1}{q}), q}(\Omega; R^{d})} &\leq D_0,\br
\| \vc{g} \|_{L^\infty((T^-, T^+) \times \Omega; R^{d})} &\leq \Ov{\vc{g}}.
\end{align}	

\begin{Proposition}[\bf Strong solutions of the observed system] \label{oP1}
Let the data belong to the class \eqref{o6}, \eqref{o7}. 
We assume the following.
\begin{itemize}
\item On $[T^-,T^+)$ the Navier--Stokes system \eqref{o1}--\eqref{o3} with periodic boundary conditions \eqref{o4} admits a solution $r, \vU$ belonging 
to the class 
\begin{align} 
	r &\in C([T^-,T^{+}); W^{1,q}(\Omega)),\ 
	\partial_t r \in C([T^-, T^{+}); L^q(\Omega)),\ \inf_{[T^-, T^{+}) \times \Ov{\Omega}} r > 0, \br
	\vU &\in L^q_{\rm loc}([T^-,T^{+}); W^{2,q} (\Omega; R^{d})), \ \partial_t \vU \in L^q_{\rm loc}([T^-, T^{+}); L^q(\Omega; R^{d})).	
	\label{o8}	
\end{align}		
\item There exists a nondecreasing function $\Gamma$ such that the solution $(r, \vU)$ admits a bound 
	\begin{align} 
	&\sup_{t \in [T^-,\tau]}  \| r(t, \cdot) \|_{W^{1,q}(\Omega)} 
	+ \sup_{t \in [T^-, \tau]} \| \partial_t r(t, \cdot) \|_{ L^q(\Omega)} + 
	\| r^{-1} \|_{L^\infty((T^-, \tau) \times \Omega)} \br	
	&+ \int_{T^-}^{\tau} \| \vU(t, \cdot) \|^q_{W^{2,q}(\Omega; R^{d})} \dt  + 
	\int_{T^-}^{\tau} \| \partial_t \vU(t,\cdot) \|^q_{L^q(\Omega; R^{d})} \dt \br 
	&\quad \leq \Gamma \left( \| r(T^-, \cdot) \|_{W^{1,q}(\Omega)} + \| r^{-1}(T^-, \cdot) \|_{L^\infty(\Omega)} + \| \vU(T^-, \cdot) \|_{W^{2(1 - \frac{1}{q}),q}(\Omega)} +  \right. \br
	&\left. {\rm ess} \sup_{ (t,x) \in (T^-, T^+) \times \Omega} | 
	\vc{g} (t,x)| + (T^+ - T^-) + \sup_{t \in (T^-, \tau)} \| r(t,\cdot) \|_{L^\infty(\Omega)} 
	 + \sup_{t \in (T^-, \tau)} \| \vU(t,\cdot) \|_{L^\infty(\Omega; R^{d})} \right)  
	\label{o9}
\end{align}		
for any $T^-\mathrel{<}\tau < T^{+}$.
\end{itemize}	
\end{Proposition}

For related local existence and conditional regularity results, see
Kotschote \cite{KOT6}, Sun, Wang, and Zhang \cite{SuWaZh1} and
\cite[Theorem 7.1]{AbBaChFe}. The latter treats the Navier--Stokes--Fourier system with inhomogeneous boundary conditions. We assume \eqref{o8}--\eqref{o9} for the periodic barotropic problem.
Adopting the notation \eqref{O1}--\eqref{O2}, we may rewrite
the estimate \eqref{o9} in the form
	\begin{align} 
	&\sup_{t \in [T^-,T^+)}  \| r(t, \cdot) \|_{W^{1,q}(\Omega)} 
	+ \sup_{t \in [T^-, T^+)} \| \partial_t r(t, \cdot) \|_{ L^q(\Omega)} + 
	\| r^{-1} \|_{L^\infty((T^-, T^+) \times \Omega)} \br	
	&+ \int_{T^-}^{T^+} \| \vU(t, \cdot) \|^q_{W^{2,q}(\Omega; R^{d})} \dt  + 
	\int_{T^-}^{T^+} \| \partial_t \vU(t,\cdot) \|^q_{L^q(\Omega; R^{d})} \dt \br 
	&\quad \leq \Gamma \Big( D_0 + \Ov{\vc{g}} + (T^+ - T^-) + \Ov{r} +  \Ov{U}  \Big)\mathrel{=:}D_*,\ q > d. 
	\label{O3}
\end{align}		
In other words, under the hypotheses of Assumption~\ref{oP1}, the observed solution $[r, \vU]$ is strong in the $L^q$\red{-}sense up to the 
time $T^+$.

\section{Data sampling period and interpolation operators}  
\label{d}
We fix the \emph{data sampling period} $[0,T]$, $T < T^+$. As already pointed out, this period can be rather short compared to the
\emph{prediction period} $[T, T^+]$, cf. Lean et al. \cite{LBHBM}. The only piece of information 
concerning the observed solution $(r, \vU)$ consists of the values of \emph{interpolation operators} at the observation times $t_1,\ldots,t_N$, where  
\begin{equation} \label{d1}
t_0 = 0 < t_1 < t_2 < \dots < t_N = T.
\end{equation}

To define the interpolation operators, we first introduce a ``mesh'' consisting of $M$ domains $\Omega_m$, $m=1, \dots, M$ so that
\begin{equation} \label{d2}
\Ov{\Omega} = \cup_{m=1}^M \Ov{\Omega}_m,\  
\Omega_m \cap \Omega_n = \emptyset \ \mbox{for}\ n \ne m,   
\end{equation}	
where
\begin{equation} \label{d2a}
{\rm diam}[\Omega_m] \leq \delta,\ |\Omega_m| \approx \delta^{d} \ \mbox{for any}\ m = 1, \dots, M.	
\end{equation}
We assume that the observation cells partition $\Omega$ up to a null set and have a uniform
Poincar\'e constant after rescaling by $\delta^{-1}$, as is the case for convex cells.

For $v \in L^1(\Omega)$ we set 
\begin{equation} \label{d3}
I_\delta [v] = \sum_{m=1}^M \left( \fint_{\Omega_m} v \dx \right)  \mathds{1}_{\Omega_m}.
\end{equation}	
Note that $I_\delta: L^2(\Omega) \to L^2(\Omega)$ is an orthogonal projection preserving positivity. In addition, 
it follows directly from the Poincar\'e inequality that 
\begin{equation} \label{d4}
\left\| v - I_\delta [v] \right\|_{L^2(\Omega)} \aleq \delta \| \nabla v \|_{ L^2(\Omega)} \mbox{ for } v\in W^{1,2}(\Omega).
\end{equation}	

The data assimilation method developed in this paper is built on the knowledge of the values 
\begin{equation} \label{d5}
I_\delta [r (t_i, \cdot)],\ I_\delta [ \vU (t_i, \cdot) ] ,\ i = 1, \dots, N, 
\end{equation}	
in the data sampling period $0 = t_0 < t_1 < \dots < t_N = T$,
where $[r, \vU]$ is the observed solution of the Navier--Stokes system.

\section{Synchronized system - data assimilation}
\label{S}

The synchronized system will be defined on the decomposition \eqref{oS3} of the time interval $[0, T^+)$. 
The field equations \eqref{oS1}, together with the periodic boundary conditions \eqref{oS2}, are interpreted in the weak sense. 
The initial conditions at the times $t_n$, $n=0,1, \dots, N$ are determined as follows:
\begin{align}
\vr(0, \cdot) &= \vr_0,\ \vr \vu(0, \cdot) = \vm_0 \ \mbox{of finite energy}, \br
\vr(t_n, \cdot) &= I_\delta [r(t_n, \cdot)], \br	
\vr \vu (t_n, \cdot) &= I_\delta [r(t_n, \cdot)] I_\delta [\vU(t_n, \cdot)] + 
I_\delta [r(t_n, \cdot)] \fint_{t_{n-1}}^{t_n} \Big( \vu(t, \cdot) - I_\delta [\vu(t, \cdot)] \Big) \dt, \br
\mbox{for}\ n &=1, \dots, N.
\label{S3}	
\end{align}	
In contrast with Hayden, Olson, and Titi \cite{HaOlTi}, the synchronized density is set to be equal to the interpolation of the 
observed density, while the velocity field depends on the behaviour of the synchronized solution in the preceding time interval $(t_{n-1}, t_n)$. 

Next, let us introduce the total energy 
\[
E(\vr, \vm) = \left\{ \begin{array}{l} \frac{1}{2} \frac{|\vm|^2}{\vr} + P(\vr)  \ \mbox{if}\ \vr > 0, \\ \\
P(\vr)  \ \mbox{if}\ \vr = 0,\ \vm = 0, \\ \\  \infty \  \mbox{otherwise}    \end{array} \right.
\]
where $\vm = \vr \vu$, and $P$ is the so-called \emph{pressure potential} satisfying 
\[
P'(\vr) \vr - P(\vr) = p(\vr) .\]
Note carefully that the total energy $E$ is a convex l.s.c\red{.} function of $(\vr, \vm) \in R^{d+1}$ as long as the pressure $p$ satisfies 
$p'(\vr) \geq 0$ for any $\vr > 0$.
The weak solutions of the synchronized system are defined as follows.

\begin{Definition}[\bf Synchronized solution] \label{SD1}

We say that $(\vr, \vu)$ is \emph{a weak solution} to the synchronized problem \eqref{oS1}--\eqref{oS3}, with the initial data 
\eqref{S3} if the following conditions hold:
\begin{itemize}
\item {\bf Regularity.} The density is nonnegative and belongs to the class 
\begin{align}
\vr &\in C_{\rm weak}([0, t_1); L^\gamma(\Omega)) \cap 
C ([0, t_1); L^1 (\Omega)),  \br	
\vr &\in C_{\rm weak}([t_{n}, t_{n + 1}); L^\gamma (\Omega)) \cap 
C ([t_{n}, t_{n+1}); L^1 (\Omega))\ \mbox{for}\  n=1, \dots, N - 1,\br  \vr &\in C_{\rm weak}([T, T^+); L^\gamma (\Omega)) \cap 
C ([T, T^+); L^1 (\Omega))
\nonumber
\end{align}
for a certain $\gamma > d/2$.  The velocity belongs to the class $\vu \in L^2(0, T^+; W^{1,2}(\Omega; R^{d}))$, and the 
momentum $\vm = \vr \vu$ belongs to the class
\begin{align}
\vr \vu &\in C_{\rm weak}([0, t_1); L^{\frac{2 \gamma}{\gamma +1}} (\Omega; R^{d})), \br	 
\vr \vu  &\in C_{\rm weak}([t_{n}, t_{n+1}); L^{\frac{2 \gamma}{\gamma +1}} (\Omega; R^{d})) \ \mbox{for}\   n=1, \dots, N-1,\br  
\vr \vu &\in C_{\rm weak}([T, T^+); L^{\frac{2 \gamma}{\gamma +1}} (\Omega; R^{d})).
\nonumber
\end{align}

\item {\bf Synchronized equation of continuity.} The integral identities 
\begin{align}
\int_0^{\tau} \intO{ \Big[ \vr \partial_t \varphi + \vr \vu \cdot \Grad \varphi \Big] } \dt &= \left[ \intO{ \vr(t, \cdot) \varphi(t, \cdot) } \right]_{t=0}^{t=\tau}
\ \mbox{for any}\ 0 \leq \tau < t_1,\ \vr(0, \cdot) = \vr_0, \br
\int_{t_n}^{\tau} \intO{ \Big[ \vr \partial_t \varphi + \vr \vu \cdot \Grad \varphi \Big] } \dt &= \left[ \intO{ \vr(t, \cdot) \varphi(t, \cdot) } \right]_{t=t_n}^{t=\tau} \ \mbox{for any}\ t_n \leq \tau < t_{n+1}, \br 
\vr(t_n, \cdot) &= I_\delta [r(t_n, \cdot)],\ n = 1, \dots, N-1, \br
\int_{T}^{\tau} \intO{ \Big[ \vr \partial_t \varphi + \vr \vu \cdot \Grad \varphi \Big] } \dt &= \left[ \intO{ \vr(t, \cdot) \varphi(t, \cdot) } \right]_{t=T}^{t=\tau} \ \mbox{for any}\ T \leq \tau < T^+, \br 
\vr(T, \cdot) &= I_\delta [r(T, \cdot)]
\label{SS1}
\end{align}	
hold for any $\varphi \in C^1([0, T^+) \times \mathbb T^d)$.

\item {\bf Synchronized momentum equation.} The integral identities
\begin{align} 
\int_0^{\tau} &\intO{ \Big[ \vr \vu \cdot \partial_t \bfphi + \vr (\vu \otimes \vu): \Grad \bfphi + 
p(\vr) \Div \bfphi \Big] } \dt \br &= \int_0^{\tau} \intO{ \Big[  \mathbb{S}(\bDu) : \Grad \bfphi - \vr \vc{g} \cdot \bfphi \Big] } \dt 	
 + \left[ \intO{ \vr \vu(t, \cdot) \cdot \bfphi (t, \cdot) } \right]_{t=0}^{t=\tau},\br 
 \mbox{for any}\ 0 &\leq \tau < t_1,\ \vr \vu(0, \cdot) = \vm_0, \br 
	\int_{t_n}^{\tau} &\intO{ \Big[ \vr \vu \cdot \partial_t \bfphi + \vr (\vu \otimes \vu): \Grad \bfphi + 
		p(\vr) \Div \bfphi \Big] } \dt \br &= \int_{t_n}^{\tau} \intO{ \Big[  \mathbb{S}(\bDu) : \Grad \bfphi - \vr \vc{g} \cdot \bfphi \Big] } \dt 	
 + \left[ \intO{ \vr \vu(t, \cdot) \cdot \bfphi (t, \cdot) } \right]_{t=t_n}^{t=\tau},\br 
 \mbox{for any}\ t_n &\leq \tau < t_{n+1}, \br 
  \vr \vu(t_n, \cdot) &= 
  I_\delta [r(t_n, \cdot)] I_\delta [\vU(t_n, \cdot)] + 
  I_\delta [r(t_n, \cdot)] \fint_{t_{n-1}}^{t_n} \Big( \vu(t, \cdot) - I_\delta[\vu(t, \cdot)] \Big) \dt,\br & n = 1 ,\dots, N-1,
\br 
\int_{T}^{\tau} &\intO{ \Big[ \vr \vu \cdot \partial_t \bfphi + \vr (\vu \otimes \vu): \Grad \bfphi + 
	p(\vr) \Div \bfphi \Big] } \dt \br &= \int_{T}^{\tau} \intO{ \Big[  \mathbb{S}(\bDu) : \Grad \bfphi - \vr \vc{g} \cdot \bfphi \Big] } \dt 	
+ \left[ \intO{ \vr \vu(t, \cdot) \cdot \bfphi (t, \cdot) } \right]_{t=T}^{t=\tau},\br
 \mbox{for any}\ T &\leq \tau < T^+, \br  
 \vr \vu(T, \cdot) 
& =   I_\delta [r(T, \cdot)] I_\delta [\vU(T, \cdot)] + 
I_\delta [r(T, \cdot)] \fint_{t_{N-1}}^{T} \Big( \vu(t, \cdot) - I_\delta[\vu(t, \cdot) ] \Big) \dt
\label{SS2}
\end{align}	
hold for any $\bfphi \in C^1([0, T^+) \times \mathbb T^d; R^d)$.

\item {\bf Energy inequality.}
The integral inequalities
\begin{align} 
- &\int_0^{\tau} \partial_t \psi  \intO{ E(\vr, \vr \vu) } \dt  + \int_0^{\tau} \psi \intO{ \mathbb{S}(\bDu) : 
		\bDu } \dt\br   
&\leq 
	\int_0^{\tau} \psi \intO{ \vr \vc{g} \cdot \vu } \dt  \mathbin{-} \left[ \psi(t) \intO{ E(\vr, \vr \vu)(t,\cdot) } \right]_{t = 0}^{t = \tau},\ 
\br\ \mbox{for any}\ 0 & \leq \tau < t_1,\	E(\vr, \vr \vu)(0, \cdot) = E(\vr_0, \vm_0), \br
- &\int_{t_n}^{\tau} \partial_t \psi  \intO{ E(\vr, \vr \vu) } \dt  + \int_{t_n}^{\tau} \psi \intO{ \mathbb{S}(\bDu) : 
	\bDu } \dt\br 
&\leq 
\int_{t_n}^{\tau} \psi \intO{ \vr \vc{g} \cdot \vu } \dt  \mathbin{-} \left[ \psi(t) \intO{ E(\vr, \vr \vu)(t,\cdot) } \right]_{t = t_n}^{t = \tau},\ \br
\mbox{for any}\ t_n &\leq \tau < t_{n+1},\ 
E(\vr, \vr \vu)(t_n,\cdot) = E(\vr(t_n, \cdot),\ \vr \vu(t_n, \cdot)),\ n = 1, \dots, N-1, \br
- &\int_T^{\tau} \partial_t \psi  \intO{ E(\vr, \vr \vu) } \dt  + \int_T^{\tau} \psi \intO{ \mathbb{S}(\bDu) : 
	\bDu } \dt\br   
&\leq 
\int_T^{\tau} \psi \intO{ \vr \vc{g} \cdot \vu } \dt  \mathbin{-} \left[ \psi(t) \intO{ E(\vr, \vr \vu)(t,\cdot) } \right]_{t = T}^{t = \tau} 
\br	
\mbox{for any}\ T &\leq \tau < T^+,\ 
E(\vr, \vr \vu)(T, \cdot) = E(\vr(T, \cdot), \vr \vu(T, \cdot)), 
	\label{SS3}
\end{align}	
hold for any $\psi \in C^1[0, T^+)$, $\psi \geq 0$.
\end{itemize}
	
\end{Definition}

The \emph{existence} of global-in-time weak solutions to the compressible Navier--Stokes system can be established provided the pressure
$p$ satisfies the growth restriction $p'(\vr)\approx\vr^{\gamma-1}$ as
$\vr\to\infty$, $\gamma>d/2$, see Lions \cite{LI4} and \cite{EF70}.

\section{Main result on the data assimilation}
\label{M}

We are ready to state our main result concerning the convergence of the data assimilation method \eqref{S3}. Let us start by introducing 
the \emph{relative energy}
\[
E \left( \vr, \vu \Big| r, \vc{U} \right) = 
\frac{1}{2} \vr |\vu - \vU |^2 + R_P(\vr \mid r), \quad\mbox{where } R_P(\vr \mid r) = P(\vr) - P'(r) (\vr - r ) - P(r).
\]
The relative energy expressed in terms of the conservative variables $(\vr, \vr \vu)$, $(r, r \vU)$ is nothing other than the 
Bregman divergence associated to the convex energy ${E}$. 

We suppose the constant $D_0$ introduced in \eqref{O2} is chosen so that 
\begin{equation} \label{M1}
\intO{ {E}(\vr_0, \vm_0 ) } \leq D_0.	 
\end{equation}
For simplicity, we assume equally distributed observation times, 
\begin{equation} \label{M2}
t_n=  n\Delta T,\quad n=0,\dots,N,\qquad \Delta T=\frac{T}{N}>0.	
\end{equation}

Our main result reads as follows.

\begin{Theorem}[\bf Convergence of the DDA method] \label{MT1}

Let $\Omega \mathrel{=}\mathbb T^d$, $d=2,3$. Suppose the pressure $p = p(\vr)$ satisfies 
\begin{equation} \label{M3}
\begin{gathered}
p \in C[0, \infty) \cap {C^2}(0, \infty),\ p(0) = 0,\ p'(\vr) > 0 \ \mbox{for}\ \vr > 0,\\
p'(\vr) \approx \vr^{\gamma - 1}\,\mbox{as }\vr\to\infty,\ \mbox{for a certain}\ \gamma > \frac{d}{2}.
\end{gathered}
\end{equation}
Let $(r, \vU)$ be the observed solution defined in $[T^-, T^+) \times \Omega$ and satisfying the hypotheses 
\eqref{O1}--\eqref{O2}  and \eqref{o8}--\eqref{O3}, with $q>\max\{d,d/(\gamma-1)\}$. 

Then for any $\ep > 0$, there exists $\delta_\ep>0$ depending on $\ep$ and the parameters 
\begin{equation} \label{M4}
D_0, \  D_*, \ \Ov{\vc{g}}, \ \Ov{r},\ \Ov{U},\ (T^+ - T^-),\ (T^+ - T), \ \mbox{and}\ \Delta T
\end{equation}
such that, for every $0<\delta\le\delta_\ep$,
\begin{equation} \label{M5}
\sup_{\tau \in [T, T^+)} \int_\Omega E(\vr,\vu\mid r,\vU)(\tau,\cdot)\,dx  < \ep   
\end{equation}
for any weak solution $(\vr, \vu)$ solving the synchronized system in the sense specified in Definition \ref{SD1}.

\end{Theorem}

Although the synchronized solution may not be uniquely determined by the data, the estimate~\eqref{M5} is universal. 
Sections~5--6 prove Theorem~\ref{MT1}; Section~7 studies its numerical approximation. 

\subsection{Uniform bounds of synchronized solutions}

Our first objective is to derive uniform bounds for the synchronized solution $(\vr, \vu)$. Here and hereafter, 
we use the symbol $\Cd$ to denote a positive constant depending on the parameters specified in \eqref{M4}. 
The pressure law, viscosities, $d$, $q$ and the uniform Poincar\'e constant in \eqref{d4} are fixed.

First note that the total mass 
\[
\mathcal M(t) = \intO{ \vr(t, \cdot) } 
\]
is bounded in terms of 
\[
\intO{\vr_0} \ \mbox{and}\ \intO{r(T^-, \cdot)} = \intO{ I_\delta [r(t, \cdot)]}
\]
since $\intO{ I_\delta [r] } = \intO{ r }$ is a constant of motion.

We may estimate the driving force in the energy inequality \eqref{SS3} as 
\begin{equation} \label{SS4}
\left| \intO{ \vr \vu \cdot \vc{g} } \right| \leq 
\intO{ \frac{1}{2}\vr |\vu|^2 } + \frac{1}{2} \mathcal M(t) \| \vc{g} \|_{L^\infty}^2 \leq \intO{ E(\vr, \vr \vu) } + \Cd.
\end{equation}
Thus we deduce from \eqref{SS3} that 
\begin{align}
\intO{ E(\vr, \vr \vu) (\tau, \cdot) } &+ \int_0^\tau \intO{ \mathbb{S}(\bDu) : \bDu } \dt 
\br &\leq \int_0^\tau \intO{ E(\vr, \vr \vu)  } \dt +  
\intO{ E(\vr_0, \vm_0)} + \tau \Cd
\nonumber 
\end{align}
for any $0 \leq \tau < t_1$. Applying Gr\"onwall's lemma, we deduce the estimate
\begin{align} 
\sup_{\tau \in [0,t_1)} \intO{ E(\vr, \vr \vu) (\tau, \cdot) } &+ 
\int_0^{t_1} \intO{ \mathbb{S}(\bDu) : \bDu } \dt \br &\leq 2\exp(\Delta T) \left[  \Delta T \Cd + 
\intO{ E(\vr_0, \vm_0)} \right].\label{SS5}
\end{align}
Repeating the same argument in the time interval $[t_n, t_{n+1})$, we get 
\begin{align} 
	\sup_{\tau \in [t_n,t_{n+1})} \intO{ E(\vr, \vr \vu) (\tau, \cdot) } &+ 
	\int_{t_n}^{t_{n+1}} \intO{ \mathbb{S}(\bDu) : \bDu } \dt \br &\leq  2\exp(\Delta T) \left[ \Delta T \Cd + 
	\intO{ E(\vr, \vm) (t_n, \cdot)} \right]\label{SS6}
\end{align}
for $n=1, \dots, N-1$.  

Finally, 
\begin{align} 
	\sup_{\tau \in [T,T^+)} \intO{ E(\vr, \vr \vu) (\tau, \cdot) } &+ 
	\int_{T}^{T^+} \intO{ \mathbb{S}(\bDu) : \bDu } \dt \br &\leq 2\exp(T^+ - T) \left[ (T^+ - T) \Cd + 
	\intO{ E(\vr, \vm) (T, \cdot)} \right]. \label{SS7}
\end{align}

In order to close the estimates, we have to evaluate recursively the ``initial data'' in \eqref{SS6}.
To this end, we first use periodic integration by parts, which gives
\begin{equation} \label{SS8}
\| \Grad\vu \|^2_{L^2(\Omega)} \leq \frac{1}{\mu} \intO{ \mathbb{S}(\bDu) : \bDu }. 
\end{equation}
This, together with \eqref{d4}, yields, for some $C_{KP}>0$,
\begin{equation} \label{SS9}
\left\| \vu - I_\delta [\vu] \right\|^2_{L^2(\Omega; R^{d})} \leq \delta^2 C_{KP}  \intO{ \mathbb{S}(\bDu) : \bDu }.
\end{equation}	
	
Evaluating $\intO{ E(\vr, \vm)(t_n, \cdot) }$ by means of \eqref{SS2}, we obtain
\begin{align}
\intO{ E(\vr, \vm)(t_n, \cdot) } &= \frac{1}{2} \intO{ I_\delta [r(t_n, \cdot)] \left| I_\delta [\vU(t_n, \cdot)] + \fint_{t_{n-1}}^{t_n} 
\Big( \vu (t, \cdot) - I_\delta [\vu(t, \cdot)] \Big) 	
\dt   \right|^2}\br   &+  \intO{ P(I_\delta[r(t_n, \cdot)])}.
\label{SS10}
\end{align}	
Here, in accordance with \eqref{SS9}, 
\begin{align}
&\intO{ \left| \fint_{t_{n-1}}^{t_n} \Big( \vu (t, \cdot) - I_\delta [\vu(t, \cdot)] \Big) 	 \dt \right|^2 }
\leq \fint_{t_{n-1}}^{t_n} \left\| \Big( \vu (t, \cdot) - I_\delta [\vu(t, \cdot)] \Big)  \right\|^2_{L^2(\Omega; R^{d})} \dt \br
&\leq \frac{\delta^2}{\Delta T} C_{KP}   \int_{t_{n-1}}^{t_{n}} 
\intO{ \mathbb{S}(\bDu) : \bDu } \dt  \br
&\leq \frac{\delta^2}{\Delta T} C_{KP} 
2\exp(\Delta T)  \left[ \Delta T \Cd + 
\intO{ E(\vr, \vm) (t_{n-1}, \cdot)} \right].
\label{SS11}			
\end{align}	

Combining \eqref{SS10} and \eqref{SS11} with the uniform bounds \eqref{O3}, we choose $0<\delta_0\le 1/2$ 
depending solely on the parameters specified in \eqref{M4} such that $\Cd\,\delta_0 e^{\Delta T}/\Delta T\le1$. Then
\begin{equation} \label{SS12}
\intO{ E(\vr, \vm) (t_{n+1}, \cdot) } \leq \Cd + \delta \intO{ E(\vr, \vm) (t_{n}, \cdot) }
\ \mbox{for any}\ n=0, \dots, N-1, \ 0 < \delta < \delta_0 <1.
\end{equation}
Consequently, using a recursive argument we conclude 
\begin{equation} \label{SS13}
\intO{ E(\vr, \vm)(t_n) } \leq \Cd \left( \frac{1 - \delta^n }{1 - \delta} \right) + 
\delta^n \intO{ E(\vr_0, \vm_0) },\ n = 1, \dots, N.
\end{equation}
We have shown the following result. 

\begin{Lemma}[\bf Bounds on the synchronized solution] \label{ML1}
Under the hypotheses of Theorem \ref{MT1}, there exists $\delta_0 > 0$ depending solely 
on the parameters \eqref{M4} such that 
\begin{align} 
\sup_{\tau \in [0,T]} \intO{ E(\vr, \vr \vu)(\tau, \cdot)} &\leq \Cd,\br
\int_0^T \intO{ \mathbb{S}(\bDu) : \bDu } \dt &\leq \Cd
\label{SS14}
\end{align}
for any synchronized solution $(\vr, \vu)$ as long as $0 < \delta < \delta_0$.
\end{Lemma}

\section{Synchronization}
\label{N}
With the uniform bounds on the synchronized solution at hand, we are ready to complete the proof 
of Theorem \ref{MT1}.

\subsection{Relative energy inequality}

The distance between the observed solution $(r, \vU)$ and the synchronized solution $(\vr, \vu)$ in 
the prediction period $[T, T^+)$ will be controlled by means of the \emph{relative energy inequality}. Following the argument of \cite{FeJiNo}, we obtain the following inequality for 
a strong solution $[r, \vU]$ and a weak solution $[\vr, \vu]$ of the compressible 
Navier--Stokes system

\begin{align} 
	&\frac{\D }{\dt} \intO{ E \left(\vr, \vu  \Big| r, \vU \right)}   + 
	\intO{ \left( \mathbb{S}(\bDu) - \mathbb{S} (\bDU) \right): \left( \bDu - \bDU \right) }\br 
	&\leq - \intO{ \vr (\vU - \vu) \cdot \Grad \vU \cdot (\vU - \vu) } \br
	&\quad -  \intO{ \Div \vU \Big( p(\vr) - p'(r) (\vr - r) -  p(r) \Big) } \br
	&\quad + \intO{ (\vr - r) \frac{1}{r} \Div \mathbb{S}(\bDU) \cdot (\vU - \vu) }                
\ \mbox{in}\ \mathcal{D}'(T,T^+).
	\label{N1}
\end{align}

In view of the uniform bounds \eqref{O3} satisfied by the observed solution, the proof 
of Theorem \ref{MT1} will be complete as soon as we show the following. 
For any $\omega > 0$, there exists $0 < \delta  < \delta_0$ such that 
\begin{equation} \label{N2}
\intO{ E \left( \vr, \vu \Big| r, \vU \right)(T, \cdot) } < \omega.  
\end{equation}

To see \eqref{N2}, we evaluate the relative energy 
\begin{align}
E \left( \vr, \vu \Big| r, \vU \right)(T, \cdot) &= 
\frac{1}{2} \vr(T, \cdot) \left| \vu(T, \cdot) - \vU(T, \cdot) \right|^2 
+R_P(\vr(T, \cdot) \mid r(T, \cdot) )
 \br 
&= \frac{1}{2} I_\delta[r] (T, \cdot) \left| \Big( I_\delta [\vU] - \vU \Big) (T, \cdot) 
- \fint_{t_{N-1}}^{t_N} \Big( I_\delta [\vu] -  \vu \Big) \dt  \right|^2 \br
&+ 
P(I_\delta[r] (T, \cdot)) - P'(r(T, \cdot))\Big( I_\delta [r] (T, \cdot) - r(T, \cdot) \Big) - 
P(r(T, \cdot)).   
\label{N3}
\end{align}
Consequently, the desired estimate \eqref{N2} follows from 
the uniform bounds \eqref{O3} for the observed solution and from \eqref{d4}, \eqref{SS9}, and \eqref{SS14}. We have completed the proof of Theorem \ref{MT1}.

\section{Finite volume approximation}
\label{F}

We apply a structure-preserving finite volume (FV) method~\cite{FLMS_NS} for the approximation of the synchronized system.

\subsection{The finite volume method}

Let $\mathcal T_h$ be a Cartesian mesh of cubes of size $h\in(0,1)$ with $h\leq \delta$, and let the mesh be such that each observation cell $\Omega_m$ is a rectangular block consisting of fine cells.  
Let $Q_h$ be the space of piecewise constant functions on $\mathcal T_h$ and let $\Pi_h$ be the cell-average projection onto $Q_h$. 
Then $I_\delta\Pi_h=\Pi_hI_\delta=I_\delta$. 
Write $Q_\delta=\Id-I_\delta$, where $\Id$ is the identity operator. 
In particular, $I_\delta Q_\delta=0$. 
We denote by $\faces$ the set of all mesh faces. 
We write $\sigma\in\faces$ for a generic face and $K\in\mathcal T_h$ for a generic cell. 
For each face $\sigma$, we fix a unit normal $\vn_\sigma$. 
If $\sigma\subset\partial K$, we denote by $\vn_{K,\sigma}$ the outward unit normal to $K$ on $\sigma$.
For $v_h\in Q_h$ and almost every $x\in\sigma$, we set
\begin{align*}
v_h^{\rm in}(x)
  &= \lim_{\varepsilon\to 0^-}
     v_h(x+\varepsilon\vn_\sigma),
& v_h^{\rm out}(x)
  &= \lim_{\varepsilon\to 0^+}
     v_h(x+\varepsilon\vn_\sigma), \\
\jump{v_h}_\sigma
  &= v_h^{\rm out}-v_h^{\rm in},
& \avg{v_h}_\sigma
  &= \frac{1}{2}(v_h^{\rm out}+v_h^{\rm in}).
\end{align*}

For a generic $\vv_h\in Q_h^d$, we set $\vv_\sigma=\avg{\vv_h}_\sigma$ and  define
\begin{align*}
 (\divh\vv_h)_K & =\frac1{|K|}
       \sum_{\sigma\subset\partial K}|\sigma|\vv_\sigma\cdot\vn_{K,\sigma},
\quad 
 |\vv_h|_{1,h}^2
 =\sum_{\sigma\in\facesint}\frac{|\sigma|}{h}|\jump{\vv_h}_{\sigma}|^2, 
   \nonumber\\
 a_h(\vv_h,\vw_h)
 &=\mu\sum_{\sigma\in\facesint}\frac{|\sigma|}{h}
       \jump{\vv_h}_\sigma\cdot\jump{\vw_h}_\sigma
   +\zeta(\divh\vv_h,\divh\vw_h)_\Omega,
\end{align*}
where $\vw_h \in Q_h^d$ and $\zeta=\lambda+\mu(1-2/d)\ge0$. 
Here $(\cdot,\cdot)_\Omega$ is the $L^2(\Omega)$ inner product (with the Euclidean product for vectors), $\|\cdot\|_2$ is the corresponding norm, and $\Pi_h$ acts componentwise on vectors. In particular, $a_h(\vv_h,\vv_h)\ge\mu|\vv_h|_{1,h}^2$.

Given the velocity field $\vu_h$, we define the upwind flux for a scalar or vector-valued cellwise constant function $v$ as 
\[
 F_\sigma(v,\vu_h)=v^{\rm up}u_\sigma-h\jump{v}_\sigma, \;  u_\sigma={\vu}_\sigma\cdot\vn_\sigma, \; 
 v^{\rm up} =\begin{cases}
  v^{\rm in} & u_\sigma\ge0,\\
    v^{\rm out} & u_\sigma< 0,
 \end{cases} 
 \quad 
  v^{\rm down} =\begin{cases}
  v^{\rm out} & u_\sigma\ge0,\\
    v^{\rm in} & u_\sigma< 0.
 \end{cases} 
\]

Let $t_{N+1}=T^+$ and let $N_T$ be a positive integer such that $\delta_t=\Delta T/N_T<1$. We set
\[
 J_n=N_T\ (0\le n<N),\quad
 J_N=\left\lceil\frac{T^+-T}{\delta_t}\right\rceil,\qquad
 \tau_n=\frac{t_{n+1}-t_n}{J_n},\quad
 t_{n,j}=t_n+j\tau_n,\quad j=0,\ldots,J_n.
\]
Thus $\tau_n=\delta_t$ for $n<N$ and $0<\tau_N\le\delta_t$.
At $t_0=0$ we prescribe a certain initial data $(\vr_h^{0,0},\vu_h^{0,0})\in Q_h\times Q_h^d$ with $\vr_h^{0,0}>0$ and set $\vm_h^{0,0}=\vr_h^{0,0}\vu_h^{0,0}$. 
For $1\le n\le N$, the values $v_h^{n,0}$ and $v_h^{n-1,J_{n-1}}$ at $t_n$ denote, respectively, the states after and before the reset. 
The zero-step state is reset according to 
\begin{align}
 R_n&=I_\delta r(t_n),\qquad
 \vc H_{h,n}=\frac{\delta_t }{\Delta T}
       \sum_{j=1}^{N_T}Q_\delta\vu_h^{n-1,j},\nonumber\\*
 \vr_h^{n,0}&=R_n,\qquad
 \vu_h^{n,0}=I_\delta\vU(t_n)+\vc H_{h,n},\qquad
 \vm_h^{n,0}=\vr_h^{n,0}\vu_h^{n,0}
 \label{F3}
\end{align}
for $n=1,\ldots,N$. Note that  the reset preserves the observed mass and velocity averages:
\[
 \int_\Omega\vr_h^{n,0}\,dx=\int_\Omega r(t_n)\,dx,\qquad
 I_\delta\vu_h^{n,0}=I_\delta\vU(t_n).
\]

\paragraph{The FV scheme.} For  $n=0,\ldots,N$ and $j=1,\ldots,J_n$,  find
$(\vr_h^{n,j},\vu_h^{n,j})\in Q_h\times Q_h^d$, $\vm_h^{n,j}=\vr_h^{n,j}\vu_h^{n,j}$,
such that
\begin{align}
 (D_t\vr_h^{n,j},\phi_h)_\Omega
 -\sum_{\sigma\in\facesint}|\sigma|
       F_\sigma(\vr_h^{n,j},\vu_h^{n,j})\jump{\phi_h}_\sigma&=0,
       \label{F1}\\
 (D_t\vm_h^{n,j},\bfvarphi_h)_\Omega
 -\sum_{\sigma\in\facesint}|\sigma|
       F_\sigma(\vm_h^{n,j},\vu_h^{n,j})\cdot\jump{\bfvarphi_h}_\sigma
 -(p(\vr_h^{n,j}),\divh\bfvarphi_h)_\Omega\nonumber\\
 +a_h(\vu_h^{n,j},\bfvarphi_h)
 &=(\vr_h^{n,j}\vc g_h^{n,j},\bfvarphi_h)_\Omega,
       \label{F2}
\end{align}
for every $\phi_h\in Q_h$ and $\bfvarphi_h\in Q_h^d$, where
\[
 D_tv_h^{n,j}=\frac{v_h^{n,j}-v_h^{n,j-1}}{\tau_n},\qquad
 \vc g_h^{n,j}=\frac1{\tau_n}
       \int_{t_{n,j-1}}^{t_{n,j}} \Pi_h \vc g(t)\,dt.
\]

\subsection{Solvability and energy stability}
We refer to our previous work  \cite{FLMS_NS} for the positivity of the density, solvability and stability of the numerical solutions to the FV scheme \eqref{F1}--\eqref{F2}. Note that the only difference relying in the external force $\vc g$, for which we leave this exercise to the reader.

\begin{Proposition}[Solvability and energy stability]\label{FP1}
Let the pressure satisfy \eqref{M3}, let $0<r(t_n)\le\overline r$ and $|\vU(t_n)|\le\overline U$ for $n=1,\ldots,N$, and let $\|\vc g\|_{L^\infty}\le\overline{g}$.
The finite volume scheme  \eqref{F1}--\eqref{F2} admits at least one solution with strictly positive density.  Every such solution preserves mass on each time interval and satisfies the energy balance
\begin{equation}
 D_t \int_\Omega E(\vr_h^{n,j},\vm_h^{n,j}) \dx +a_h(\vu_h^{n,j},\vu_h^{n,j})
       +\mathcal N_h^{n,j} 
   =(\vr_h^{n,j}\vc g_h^{n,j},\vu_h^{n,j})_\Omega,
 \label{F4}
\end{equation}
where 
\begin{align*}
 \mathcal N_h^{n,j}
 =\sum_{\sigma\in\facesint}|\sigma|\Big[&
   \big(\tfrac12|u_\sigma^{n,j}|(\vr_h^{n,j})^{\rm up}
              +h\avg{\vr_h^{n,j}}_{\sigma} \big)|\jump{\vu_h^{n,j}}_{\sigma}|^2\nonumber\\
 &+|u_\sigma^{n,j}|R_P((\vr_h^{n,j})^{\rm up}\mid(\vr_h^{n,j})^{\rm down})
       +h\jump{\vr_h^{n,j}}_{\sigma}\jump{P'(\vr_h^{n,j})}_{\sigma} \Big]\\
+ \frac1{\tau_n} \int_\Omega\Big[&
       \tfrac12\vr_h^{n,j-1}|\vu_h^{n,j}-\vu_h^{n,j-1}|^2
              +R_P(\vr_h^{n,j-1}\mid\vr_h^{n,j})\Big]dx \geq 0.
\end{align*}
Moreover,
\begin{equation}
 \max_{n,j} \int_\Omega E(\vr_h^{n,j},\vm_h^{n,j}) \dx 
 +\sum_{n=0}^{N}{\tau_n} \sum_{j=1}^{ J_n}
    \big[a_h(\vu_h^{n,j},\vu_h^{n,j})
          +\mathcal N_h^{n,j} \big]\le C,
 \label{F5}
\end{equation}
with $C$ depending on the data and the fixed observation schedule but independent of $h,\delta_t,\delta$. 
\end{Proposition}

\subsection{Discrete relative energy within one observation period}

For $0\le n\le N$ and $0\le j\le J_n$, we set
\begin{align*}
 \mathcal E_h^{n,j}&=\int_\Omega E(\vr_h^{n,j},\vu_h^{n,j}\mid r (t_{n,j}),\vU (t_{n,j}) )\,dx,\\
\mathcal D_h^{n,j}&=a_h(\vu_h^{n,j}-\Pi_h\vU(t_{n,j}),
                   \vu_h^{n,j}-\Pi_h\vU(t_{n,j})).
\end{align*}
We denote the initial relative energy by $e_0=\mathcal E_h^{0,0}$ and the relative energy after the reset at $t_n$ by
\[
e_n = \mathcal E_h^{n,0} = \int_\Omega E(R_n,\vu_h^{n,0}\mid r(t_n),\vU(t_n))\,dx,\qquad 1\le n\le N.
\]

Recalling \cite[Theorem~3.2]{FLS} we have the relative energy estimates in the time interval $[t_n,t_{n+1}]$.
\begin{Theorem}\label{FT1}
In addition to the hypotheses of Proposition~\ref{FP1}, let $(r,\vU)$ be a classical solution of the compressible Navier--Stokes system \eqref{o1}--\eqref{o4} satisfying 
\begin{equation}
 (r,\vU)\in C^1([0,T^+];W^{2,\infty}(\Omega;R^{d+1})),\qquad
 0<\underline r\le r\le\overline r.
 \label{Fregularity}
\end{equation}
Let $\{(\vr_h^{n,j},\vu_h^{n,j})\}_{j=0}^{J_n}$ be a numerical solution of the FV scheme \eqref{F1}--\eqref{F2} with the prescribed initial state for $n=0$ and the reset \eqref{F3} for $n\ge1$.
On each interval we extend the nodal values of $v_h\in\{\vr_h,\vu_h\}$ by
\begin{equation}\label{T-extend}
v_h(t_n)=v_h^{n,0},\qquad v_h(t)=v_h^{n,j} \quad\mbox{for } t\in(t_{n,j-1},t_{n,j}], \; j=1,\cdots, J_n.
\end{equation}
Let the numerical solution be uniformly bounded, i.e., there exist positive constants $\overline{\rho}$ and $\overline{u}$  such that for $0\le n\le N$ and $1\le j\le J_n$
\begin{equation}
\vr_h^{n,j}\le \overline{\rho},\; |\vu_h^{n,j}| \le \overline{u} .
 \label{F9}
\end{equation}
Then for $n=0,\ldots,N$ and any $\tau \in [t_n,t_{n+1}]$
\begin{equation}
 \sup_{t_n \leq t \leq \tau} {\mathcal E}_h(t)
       +\int_{t_n}^\tau\mathcal D_h(t) \dt
 \le C
       \big(e_n+h+\delta_t \big),
 \label{F10}
\end{equation}
where $C$ depends on $d$, $T^+$, the pressure law, the viscosity coefficients, $\|\vc g\|_{L^\infty}$,
the bounds in \eqref{F5} and \eqref{F9}, $1/\underline{r}$ and the norm of $(r,\vU)$ in \eqref{Fregularity},
but is independent of $n$, $h$, $\delta_t$ and $\delta$.
\end{Theorem}

\subsection{Historical error and prediction}

Next, we estimate the relative energy $e_n$ at the restart time $t_n$. 
We write
\[
 \Phi_n=\int_\Omega R_P(R_n\mid r(t_n))\dx,\qquad
 \vc b_{h,n}=Q_\delta\Pi_h\left[
       \frac{\delta_t}{\Delta T}\sum_{j=1}^{N_T}\vU(t_{n-1,j})
       -\vU(t_n)\right].
\]
\begin{Lemma}[Error at an observation time]\label{FLreset}
Under \eqref{M3} and \eqref{Fregularity}, there exist constants $C_r,C>0$,
independent of $n,h,\delta_t,\delta$, such that
\[
 0\le a_n:=\Phi_n+C_r\big(\|\vc b_{h,n}\|_2^2+h^2\big)
 \le C\big(\delta^2+\delta^2\Delta T^2+h^2\big)
\]
and the reset \eqref{F3} satisfies
\begin{equation}
 e_n \le a_n
       +\frac{C_{r}\delta^2}{\Delta T}\delta_t \sum_{j=1}^{N_T}\mathcal D_h^{n-1,j},
 \qquad n=1,\ldots,N.
 \label{F12}
\end{equation}
Moreover, under the hypotheses of Theorem~\ref{FT1}, there exists
$K\ge 1$, independent of $n, h, \delta_t,\delta$,
such that, with $\theta=\frac{C_rK\delta^2}{\Delta T}$, the restart errors satisfy
\begin{equation}
 e_n\le\theta e_{n-1}+a_n+\theta(h+\delta_t ),\qquad n=1,\ldots,N.
 \label{F13}
\end{equation}
\end{Lemma}
\begin{proof}
Since the meshes are nested, we have $\vu_h^{n,0}\in Q_h^d$. 
The orthogonality of $\Pi_h$ therefore gives
\begin{equation}\label{Pih}
\begin{aligned}
e_n
= {}&\frac12\int_{\Omega}R_n|\vu_h^{n,0}-\Pi_h\vU(t_n)|^2\dx
+\frac12\int_{\Omega}R_n|(\Pi_h\vU-\vU)(t_n)|^2\dx +\Phi_n.
\end{aligned}
\end{equation}
Set
\[
\vw_h^{n-1,j}=\vu_h^{n-1,j}-\Pi_h\vU(t_{n-1,j}).
\]
A direct calculation gives
\[
 \vu_h^{n,0}-\Pi_h\vU(t_n)
   =\frac{\delta_t }{\Delta T}
       \sum_{j=1}^{N_T}Q_\delta\vw_h^{n-1,j}
       +\vc b_{h,n}.
\]
We use Jensen's inequality and the discrete Poincar\'e inequality
\begin{equation}\label{F11}
 \|Q_\delta\vv_h\|_2^2\le C\delta^2|\vv_h|_{1,h}^2,
 \qquad \vv_h\in Q_h^d
\end{equation}
together with $a_h(\vv_h,\vv_h)\ge\mu|\vv_h|_{1,h}^2$ to obtain
\begin{align*}
 \frac12\int_{\Omega} R_n |\vu_h^{n,0}-\Pi_h\vU(t_n)|^2\dx
 &\leq \overline r\frac{\delta_t}{\Delta T}
      \sum_{j=1}^{N_T}\|Q_\delta\vw_h^{n-1,j}\|_2^2
      +\overline r\|\vc b_{h,n}\|_2^2\\
 &\leq \frac{C_r\delta^2}{\Delta T}\delta_t
      \sum_{j=1}^{N_T}\mathcal D_h^{n-1,j}+C_r\|\vc b_{h,n}\|_2^2.
\end{align*}

Since $R_n,r(t_n)\in[\underline r,\overline r]$, the cellwise Poincar\'e inequality, Taylor's theorem and \eqref{d4} give
\begin{equation}\label{R23}
\begin{aligned}
&\frac12  \int_{\Omega}  R_n |\Pi_h\vU(t_n) - \vU(t_n)|^2 \dx
\le C h^2\|\nabla\vU(t_n)\|_2^2,\\
0\le{}\Phi_n
&\le \tfrac12\sup_{[\underline r,\overline r]} P''\,
           \|I_\delta r(t_n)-r(t_n)\|_2^2 
\le C\delta^2\|\nabla r(t_n)\|_2^2.
\end{aligned}
\end{equation}
Combining these estimates with \eqref{Pih} yields \eqref{F12}. 
To estimate $a_n$, we use $Q_\delta\Pi_h=\Pi_hQ_\delta$,
the $L^2$-contractivity of $\Pi_h$, Jensen's inequality and \eqref{d4} to obtain
\begin{align*}
& \|\vc b_{h,n}\|_2^2 \leq
\frac{\delta_t}{\Delta T}\sum_{j=1}^{N_T}\|Q_\delta\Pi_h[\vU(t_{n-1,j})-\vU(t_n)]\|_2^2\\
&\qquad\leq C\delta^2\frac{\delta_t}{\Delta T}\sum_{j=1}^{N_T}
\|\Grad[\vU(t_{n-1,j})-\vU(t_n)]\|_2^2
\le C\delta^2 \Delta T^2
\|\Grad\partial_t\vU\|_{L^\infty(t_{n-1},t_n;L^2)}^2.
\end{align*}
This and \eqref{R23} give the stated bound on $a_n$.
Next, \eqref{F10} applied on the previous interval $(t_{n-1},t_n)$ gives
\[
 \delta_t\sum_{j=1}^{N_T}\mathcal D_h^{n-1,j}
 =\int_{t_{n-1}}^{t_n}\mathcal D_h(t)\dt
 \le K(e_{n-1}+h+\delta_t).
\]
Substitution into \eqref{F12} gives \eqref{F13}.
\end{proof}

\begin{Corollary}[Error from initialization to prediction]\label{FC1}
Assume the hypotheses of Theorem~\ref{FT1} on all intervals, including $[T,T^+]$. Then
\begin{equation*}
 e_N\le\theta^N e_0+
       \sum_{i=1}^{N}\theta^{N-i}\big[a_i+\theta(h+\delta_t)\big].
\end{equation*}
If $\theta<1$,  then on the prediction interval we have
\begin{equation}
 \max_{0\le j\le J_N}\mathcal E_h^{N,j}
       + \tau_N \sum_{j=1}^{J_N}\mathcal D_h^{N,j}
 \le Ce^{C(T^+-T)}
       \left[\theta^Ne_0+
                    \frac{\delta^2+h+\delta_t }{1-\theta}\right].
 \label{F15}
\end{equation}
\end{Corollary}

\begin{proof}
Iteration of \eqref{F13} gives the estimates of $e_N$.  For the fixed schedule, Lemma~\ref{FLreset} implies
$a_n\le C(\delta^2+h^2)$. Sum the geometric series, use $h^2\le h<1$,
and apply \eqref{F10} on $[T,T^+]$ to obtain \eqref{F15}.
\end{proof}

\section{Numerical experiments}
\label{sec:experiments}

In the numerical experiments, we take $p(z)=P(z)=z^2$ and $\mu=\lambda=0.01$. We write $x=(x_1,x_2)$ on the unit square $\Omega$ with periodic boundary conditions and use an $L\times L$ grid of width $h=1/L$. The $M=m_0\times m_0$ observation blocks have diameter $\delta=\sqrt{2}/m_0$, with $m_0$ dividing $L$. We take resets at $t_n$ for $n=1,\cdots, N=10$.  There is no reset at $t_0=0$. 
We consider the explicit reference solution
\begin{align*}
 r(t,x)&=1+0.2\sin(2\pi t)\cos(2\pi x_1)\cos(2\pi x_2),\\
 \vU(t,x)&=\frac{1}{r(t,x)}
 \begin{pmatrix}
 (0.2-0.1\cos(2\pi t))\sin(2\pi x_1)\cos(2\pi x_2)\\
 -(0.2+0.1\cos(2\pi t))\cos(2\pi x_1)\sin(2\pi x_2)
 \end{pmatrix}
\end{align*}
driven by the external force $\vc g$ in the momentum equation satisfying
\[
 \vc g=\partial_t\vU+(\vU\cdot\nabla)\vU+2\nabla r
 -\frac{\mu\Delta\vU+\lambda\nabla\operatorname{div}\vU}{r}.
\]

We take the initial data $\vr_h^{0,0}=1$, $\vu_h^{0,0}=-\Pi_h\vU(0)$ and run the FV scheme with history reset \eqref{F3} till $T=0.75$ and continue the prediction till $T^+ =0.8$. 
The time step is chose such that $N_T=\lceil\Delta T/h\rceil$ and $\delta_t=\Delta T/N_T\approx h$.
We record the time evolution of the relative energy $\mathcal E_h(t)$ and the traces at $t_n$ with the post-reset state for $e_n$.

\begin{figure}[!htbp]
\centering
\includegraphics[width=.98\linewidth]{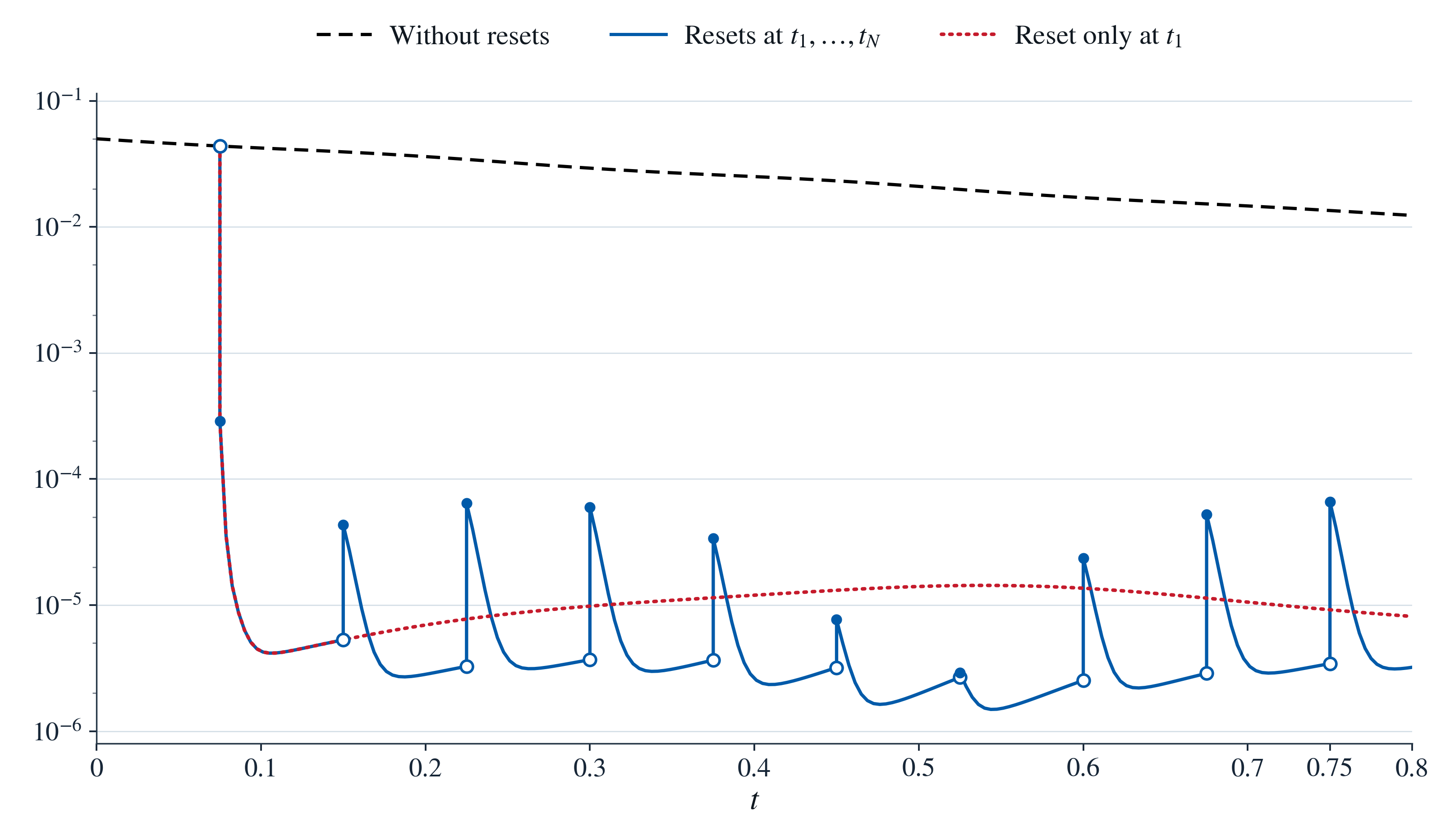}
\caption{Time evolution of relative energy with the mesh parameters $L=256$ and $m_0=32$:  without resets (black dashed line), with resets at $t_j$ for $j= 1,\dots,N$ (blue solid line), and with reset only at $t_1$ (red dotted line).  Open and filled circles mark pre- and post-reset values.}
\label{fig:time}
\end{figure}

\paragraph{With and without resets.}
In this experiment we compare the relative energy for the solution computed with and without history resets. Figure~\ref{fig:time} shows that the first reset sharply reduces the relative energy. Although subsequent resets cause temporary increases, resetting at every observation gives the smallest relative energy at $T^+$.

\begin{figure}[!htbp]
  \centering
  \includegraphics[width=.74\linewidth]{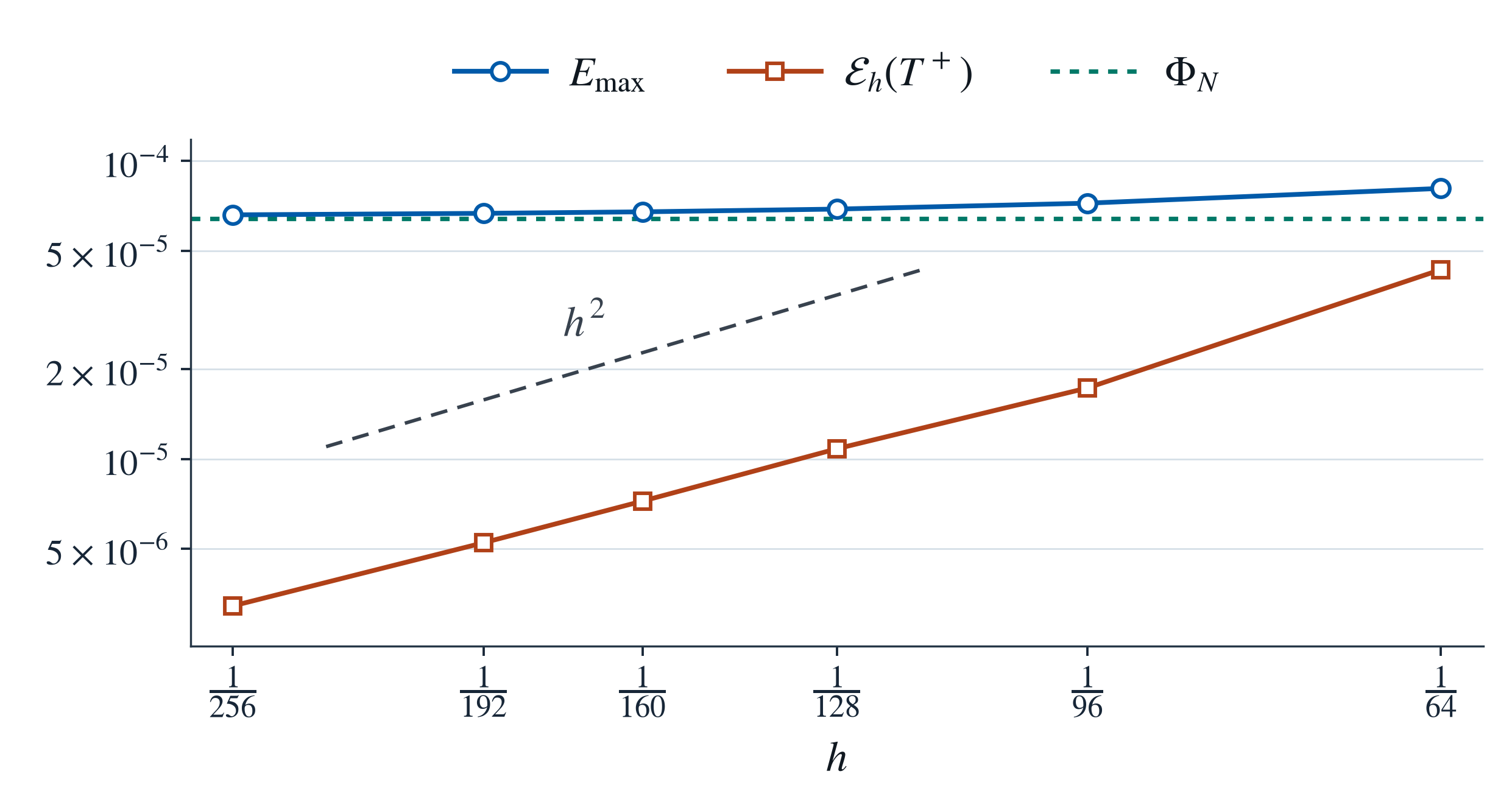}\par
  {\small (a) $m_0=32$\par}
  \medskip
  \begin{minipage}[t]{.49\linewidth}
    \centering
    \includegraphics[width=\linewidth]{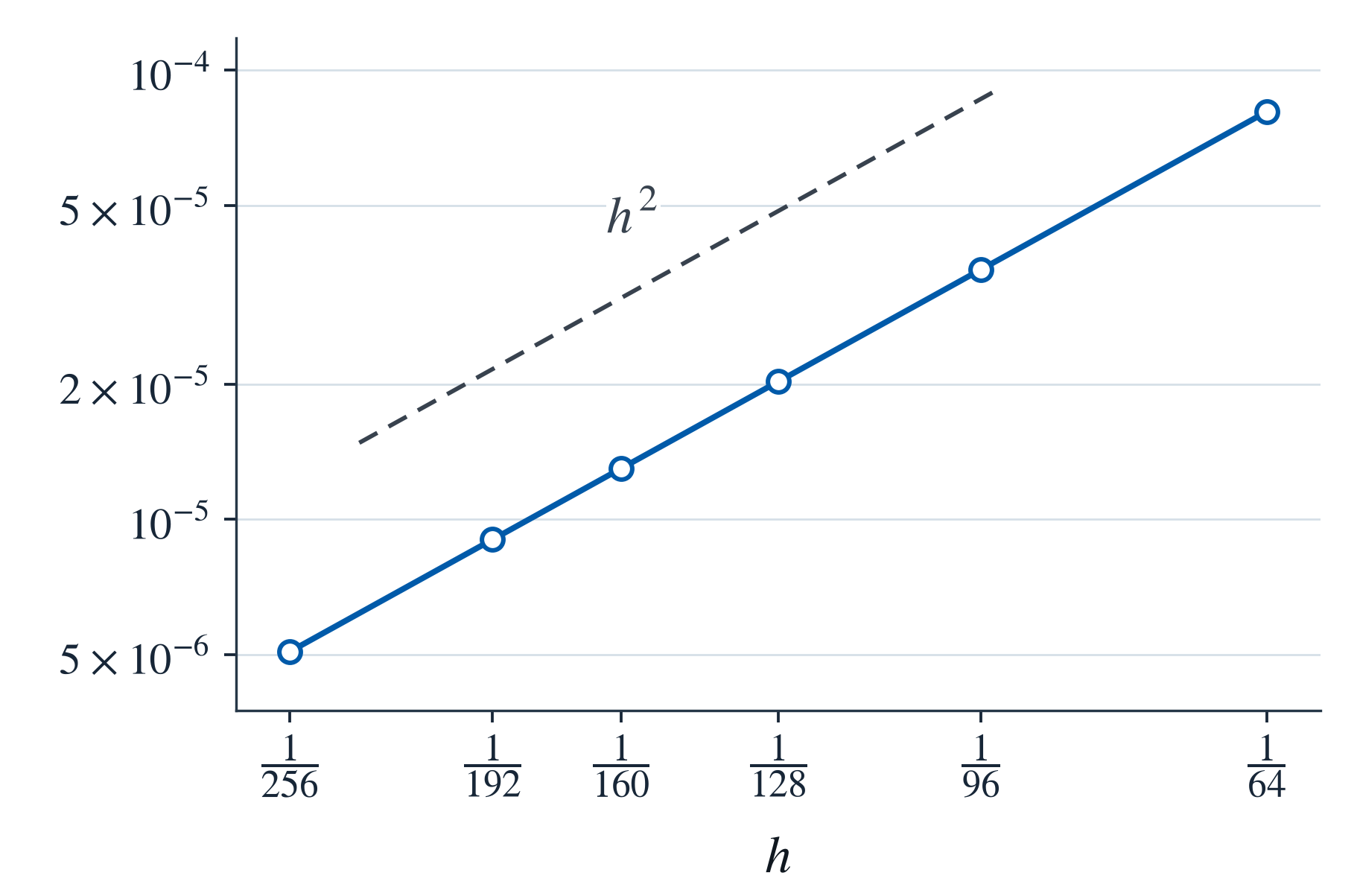}\par
    {\small (b) $m_0=L/2$\par}
  \end{minipage}\hfill
  \begin{minipage}[t]{.49\linewidth}
    \centering
    \includegraphics[width=\linewidth]{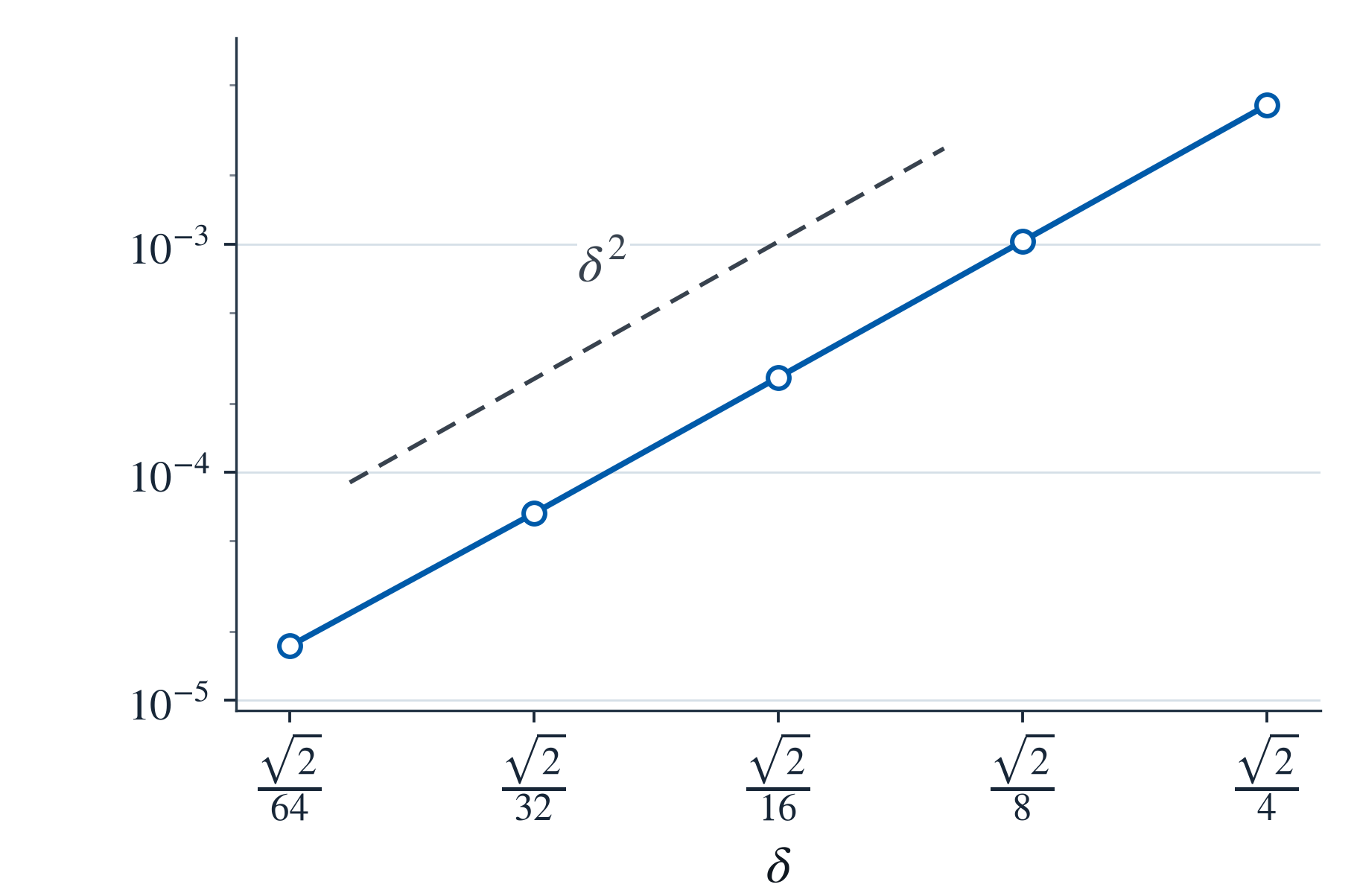}\par
    {\small (c) $L=256$\par}
  \end{minipage}
  \caption{Maximum relative energy during prediction as a function of $h$ and $\delta$.}
  \label{fig:max}
\end{figure}

\paragraph{Influence of parameter.}
Denote $E_{\max}=\max_{0\le j\le J_N}\mathcal E_h^{N,j}$.  
In Figure~\ref{fig:max}(a) and (b), we vary $L\in\{64,96,128,160,192,256\}$ with $m_0=32$ and $m_0=L/2$, respectively. In Figure~\ref{fig:max}(c), we fix $L=256$ and vary $m_0\in\{4,8,16,32,64\}$.

For fixed $m_0$, \eqref{Pih} gives $E_{\max}\ge e_N\ge\Phi_N$, where $\Phi_N \leq C \delta^2$ but independent of $h$, see \eqref{R23}. In Figure~\ref{fig:max}(a), we can see that the value of $E_{\max}$ is bounded below by $\Phi_N$ for fixed $\delta = \sqrt{2}/m_0$, while $\mathcal E_h(T^+)$ continues to decrease for smaller $h$. In (b) and (c), $E_{\max}$ follows the $h^2$ and $\delta^2$ reference slopes, respectively. 

\clearpage


\begin{thebibliography}{10}


\bibitem{AbBaChFe}
A.~Abbatiello, D.~Basari{\'c}, N.~Chaudhuri, and E.~Feireisl.
\newblock Local existence and conditional regularity for the {Navier}--{Stokes}--{Fourier} system driven by inhomogeneous boundary conditions.
\newblock {\em J. Evol. Equ.}, {\bf 26}, No.~83, 2026.


	
	\bibitem{ALZ}
M.~Anandan, M.~Luk\'a\v{c}ov\'a-Medvid'ov\'a,
and J.~Zhang.
\newblock Continuous data assimilation for the compressible
{Navier--Stokes} equations.
\newblock arXiv:2612.14037, 2026.
	
	\bibitem{AzOlTi}
	A.~Azouani, E.~Olson, and E.~S. Titi.
	\newblock Continuous data assimilation using general interpolant observables.
	\newblock {\em J. Nonlinear Sci.}, {\bf 24}(2):277--304, 2014.
	
	\bibitem{BUCLGS}
	T.~Buckmaster, G.~Cao-Labora, and J.~G\'omez-Serrano.
	\newblock Smooth self-similar imploding profiles to 3{D} compressible {E}uler.
	\newblock {\em Quart. Appl. Math.}, {\bf 81}(3):517--532, 2023.
	
	\bibitem{EF70}
	E.~Feireisl.
	\newblock {\em Dynamics of viscous compressible fluids}.
	\newblock Oxford University Press, Oxford, 2004.
	
	\bibitem{Feireisl2026DA}
E.~Feireisl.
\newblock Data assimilation for the barotropic {Navier--Stokes} system.
\newblock {\em Discrete Contin. Dyn. Syst.}, {\bf 62}:105578, 2027.
	
	\bibitem{FeJiNo}
	E.~Feireisl, Bum~Ja Jin, and A.~Novotn{\' y}.
	\newblock Relative entropies, suitable weak solutions, and weak-strong
	uniqueness for the compressible {N}avier-{S}tokes system.
	\newblock {\em J. Math. Fluid Mech.}, {\bf 14}:717--730, 2012.
	
	
\bibitem{FLMS_NS}
E.~Feireisl, M.~Luk\'a\v cov\'a-Medvid'ov\'a, H.~Mizerov\'a, and B.~She.
\newblock Convergence of a finite volume scheme for the compressible
{Navier--Stokes} system.
\newblock {\em ESAIM Math. Model. Numer. Anal.}, {\bf 53}(6):1957--1979, 2019.

\bibitem{FLS}
E.~Feireisl, M.~Luk\'a\v cov\'a-Medvid'ov\'a, and B.~She.
\newblock Improved error estimates for the finite volume and the {MAC}
schemes for the compressible {Navier--Stokes} system.
\newblock {\em Numer. Math.}, {\bf 153}:493--529, 2023.
	
	\bibitem{FoMoTi}
	C.~Foias, C.~F. Mondaini, and E.~S. Titi.
	\newblock A discrete data assimilation scheme for the solutions of the
	two-dimensional {N}avier-{S}tokes equations and their statistics.
	\newblock {\em SIAM J. Appl. Dyn. Syst.}, {\bf 15}(4):2109--2142, 2016.
	
	\bibitem{HaLeMTiHoKn}
	M.~A.~R. Hammoud, O.~Le~Ma{\^{\i}}tre, E.~S. Titi, I.~Hoteit, and O.~Knio.
	\newblock Continuous and discrete data assimilation with noisy observations for
	the {Rayleigh}-{B{\'e}nard} convection: a computational study.
	\newblock {\em Comput. Geosci.}, {\bf 27}(1):63--79, 2023.
	
	\bibitem{HaOlTi}
	K.~Hayden, E.~Olson, and E.~S. Titi.
	\newblock Discrete data assimilation in the {Lorenz} and {2D} {Navier}-{Stokes}
	equations.
	\newblock {\em Physica D}, {\bf 240}(18):1416--1425, 2011.
	
	
	\bibitem{LBHBM}
	P.~Lean, M.~Bonavita, E.~H{\' o}lm, and T.~McNally.
	\newblock Continuous data assimilation for the {I}{F}{S}.
	\newblock {\em ECMWF Newsletter}, {\bf 158}:21--26, Winter 2018/2019.
	
	\bibitem{LI4}
	P.-L. Lions.
	\newblock {\em Mathematical topics in fluid dynamics, Vol.2, Compressible
		models}.
	\newblock Oxford Science Publication, Oxford, 1998.
	
	\bibitem{MeRaRoSz}
	F.~Merle, P.~Rapha\"{e}l, I.~Rodnianski, and J.~Szeftel.
	\newblock On the implosion of a compressible fluid {I}: smooth self-similar
	inviscid profiles.
	\newblock {\em Ann. of Math.}, {\bf 196}(2):567--778, 2022.
	
	\bibitem{MeRaRoSzbis}
	F.~Merle, P.~Rapha\"{e}l, I.~Rodnianski, and J.~Szeftel.
	\newblock On the implosion of a compressible fluid {II}: singularity formation.
	\newblock {\em Ann. of Math.}, {\bf 196}(2):779--889, 2022.

\bibitem{KOT6}
M.~Kotschote.
\newblock Strong solutions to the compressible non-isothermal {N}avier--{S}tokes equations.
\newblock {\em Adv. Math. Sci. Appl.}, {\bf 22}(2):319--347, 2012.

\bibitem{SuWaZh1}
Y.~Sun, C.~Wang, and Z.~Zhang.
\newblock A {B}eale--{K}ato--{M}ajda blow-up criterion for the 3-{D} compressible {N}avier--{S}tokes equations.
\newblock {\em J. Math. Pures Appl.}, {\bf 95}(1):36--47, 2011.



\end{thebibliography}

\def\cprime{$'$} \def\ocirc#1{\ifmmode\setbox0=\hbox{$#1$}\dimen0=\ht0
	\advance\dimen0 by1pt\rlap{\hbox to\wd0{\hss\raise\dimen0
			\hbox{\hskip.2em$\scriptscriptstyle\circ$}\hss}}#1\else {\accent"17 #1}\fi}

\end{document}